\pdfoutput=1
\documentclass[11pt]{article}

\usepackage[margin=1in]{geometry}
\usepackage{amsmath}
\usepackage{tikz}
\usepackage{hyperref}

\title{Which Integer Rectangles Require a Square of Side Length 7?}
\author{Omer Tal\thanks{Einstein Institute of Mathematics, The Hebrew University of Jerusalem. Email: \texttt{omer.tal@mail.huji.ac.il}.}}
\date{}

\hypersetup{
  pdftitle={Which Integer Rectangles Require a Square of Side Length 7?},
  pdfauthor={Omer Tal},
}

\definecolor{ink}{HTML}{253942}
\definecolor{tile2}{HTML}{DEECEF}
\definecolor{tile3}{HTML}{A9CDD1}
\definecolor{tile5}{HTML}{F0D5A3}
\definecolor{tile7}{HTML}{CBC3E3}

\tikzset{
  tiling/.style={x=0.32cm, y=0.32cm},
  tile/.style={draw=ink, line width=0.4pt},
}

\newcommand{\drawtile}[3]{%
  \filldraw[tile, fill=tile#3] (#1,#2) rectangle ++(#3,#3);%
}

\newcommand{\tilegrid}[5]{%
  \begin{scope}[shift={(#1,#2)}]
    \pgfmathtruncatemacro{\nx}{round(#3/#5)-1}%
    \pgfmathtruncatemacro{\ny}{round(#4/#5)-1}%
    \foreach \i in {0,...,\nx}{%
      \foreach \j in {0,...,\ny}{%
        \drawtile{\i*#5}{\j*#5}{#5}%
      }%
    }%
  \end{scope}%
}

\begin{document}
\maketitle
\vspace{-12pt}

\begin{abstract}
Which of the integer rectangles that can be tiled with integer squares of side length at least $2$ require a square of side length $7$? It was suggested that there are infinitely many rectangles that cannot be tiled without it, but in this paper we show that there are actually only seven such rectangles up to rotation.
\end{abstract}

\section{Introduction}
People have been tiling rectangles with squares for well over a century. A rectangle with integer sides can always be tiled by $1\times1$ squares, so to make the problem interesting one rules those out. The MIT CompGeom Group \cite{mit} did exactly this, they characterized the integer rectangles that can be tiled by squares of integer side length at least $2$. Their paper also gives a good account of the earlier work, and we refer the reader there for the history.

Their tilings use only four square side lengths: $2$, $3$, $5$, and $7$. When both sides are at least $20$, the first three sizes are enough, so a $7\times7$ square is needed only in some narrow rectangles. At the end of their paper they noticed that their tilings of $7\times n$, $13\times n$, and $17\times n$ rectangles seemed to need a square of side length $7$ for infinitely many $n$, and asked whether this could be proved. It turns out that it cannot, only finitely many rectangles need one, and we find all of them.

Some of the constructions we need already appear in the MIT paper. We also use a result of Labrousse and Ram\'irez Alfons\'in \cite{lr}, which lets us replace any square other than the $7\times7$ square by squares of side lengths $2$, $3$, and $5$. The main work is an exact description of the attainable lengths at heights $7$ and $9$, together with a bound that settles every other height.

\subsection{Our results}
Up to rotation, exactly seven tileable rectangles require a square of side length $7$:
\[
\begin{gathered}
  7\times7,\quad 7\times14,\quad 7\times17,\quad 7\times21,\quad 7\times27,\\
  9\times14,\quad 9\times17.
\end{gathered}
\]
In particular, every rectangle with both dimensions at least $10$ can be tiled by squares of side lengths $2$, $3$, and $5$. The rectangle $9\times17$ shows that $10$ is the least possible bound.

\section{Proof of the classification}
By Corollary~2(a) of Labrousse and Ram\'irez Alfons\'in \cite{lr}, every square of integer side length at least $2$, except the $7\times7$ square, can be tiled by squares of side lengths $2$, $3$, and $5$. Throughout, we refer to a square of side length $k$ as a $k$-square. Thus, in any tiling, we may subdivide the tiles of side length other than $7$ and leave the $7$-squares in place. It follows that a rectangle requires a $7$-square exactly when it can be tiled using side lengths $2,3,5,7$ but cannot be tiled using side lengths $2,3,5$.

For a height $h$ and a set $A$ of allowed square sizes, let $L_h(A)$ denote the set of lengths $n$ for which the $h\times n$ rectangle admits a tiling by squares with side lengths in $A$. By the reduction above, the lengths $n$ for which the $h\times n$ rectangle requires a $7$-square are precisely
\[
  L_h(\{2,3,5,7\}) \setminus L_h(\{2,3,5\}).
\]

Placing two rectangles of the same height end to end adds their lengths, so both sets are closed under addition. We include zero in each set by convention and write $\langle a_1,\ldots,a_k\rangle$ for the set of all nonnegative integer combinations of $a_1,\ldots,a_k$.

\subsection{Strips of height \texorpdfstring{$7$}{7}}
\begin{figure}[htbp]
\centering
\begin{tikzpicture}[tiling]
  \begin{scope}
    \tilegrid{0}{0}{6}{2}{2}
    \tilegrid{0}{2}{6}{2}{2}
    \tilegrid{0}{4}{6}{3}{3}
    \node[below] at (3,-0.2) {$7\times6$};
  \end{scope}

  \begin{scope}[shift={(8,0)}]
    \tilegrid{0}{0}{10}{2}{2}
    \tilegrid{0}{2}{10}{5}{5}
    \node[below] at (5,-0.2) {$7\times10$};
  \end{scope}

  \begin{scope}[shift={(20,0)}]
    \tilegrid{0}{2}{5}{5}{5}
    \tilegrid{8}{0}{5}{5}{5}
    \tilegrid{5}{2}{3}{3}{3}
    \tilegrid{0}{0}{8}{2}{2}
    \tilegrid{5}{5}{8}{2}{2}
    \node[below] at (6.5,-0.2) {$7\times13$};
  \end{scope}
\end{tikzpicture}
\caption{Tilings of the three generating lengths at height $7$ using squares of side lengths $2$, $3$, and $5$. These tilings also appear in \cite[Fig.~1]{mit}.}
\label{fig:seven}
\end{figure}
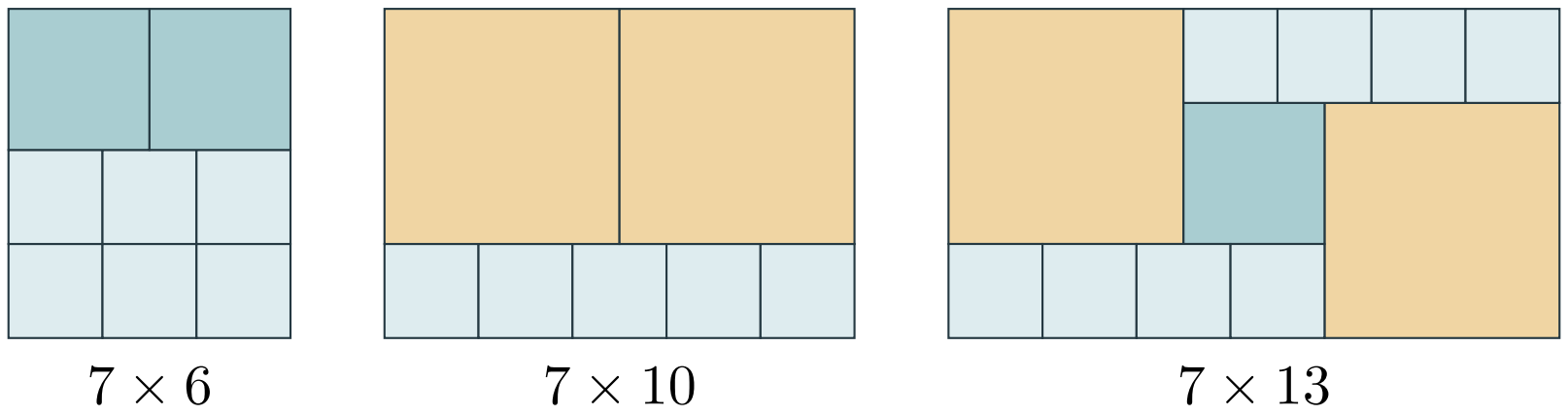

We claim that
\[
  L_7(\{2,3,5\}) = \langle 6,10,13\rangle
  \qquad\text{and}\qquad
  L_7(\{2,3,5,7\}) = \langle 6,7,10\rangle.
\]
For the first equality, Figure~\ref{fig:seven} gives tilings of lengths $6$, $10$, and $13$ using only squares of side lengths $2,3,5$. Placing copies of these tilings end to end gives every length in $\langle 6,10,13\rangle$.

Conversely, suppose that a $7\times n$ rectangle is tiled by squares of side lengths $2,3,5$. Let $a$ be the number of squares of side length $3$ and $b$ the number of squares of side length $5$. A vertical line that misses all tile vertices crosses exactly one odd square, as the side lengths of the squares it crosses sum to $7$, and three odd squares would already need height at least $9$. Thus the horizontal projections of the odd squares cover the length of the rectangle and have disjoint interiors. In particular,
\[
  n = 3a + 5b.
\]
To determine the parity of $b$, number the seven unit rows from $0$ at the bottom to $6$ at the top, and mark rows $0,2,3,5,6$. There are $5n$ marked cells. Each square of side length $2$ or $3$ covers an even number of marked cells. Every $5$-square touches either the bottom or the top of the rectangle, since otherwise it doesn't leave room for any other legal square. A $5$-square at the bottom covers $15$ marked cells, whereas one at the top covers $20$. Counting modulo two, we find that the number of bottom $5$-squares has the same parity as $n$. Reflecting the marking gives the same conclusion for the top $5$-squares.

It follows that $b$ is even. If $n$ is even, then $a$ is also even, so
\[
  n = 6\frac{a}{2} + 10\frac{b}{2}.
\]
If $n$ is odd, then $a$ is odd and there is at least one $5$-square at each of the top and bottom edges. In particular, $b\ge2$ so
\[
  n = 13 + 6\frac{a-1}{2} + 10\frac{b-2}{2}.
\]
In both cases $n\in\langle 6,10,13\rangle$, proving the first equality.

Now allow squares of side length $7$. Each such square spans the full height, so cutting along its vertical edges leaves $7$-squares and rectangles tiled without them. Conversely, any of these pieces can be joined end to end. The attainable lengths are therefore $\langle 6,7,10,13\rangle=\langle 6,7,10\rangle$, since $13=6+7$.

It remains to compare the two sets. Both contain $6$ and are closed under addition, so in each residue class modulo six it suffices to find the least attainable length. Including zero by convention, these least lengths are
\[
\begin{array}{c|rrrrrr}
  \text{Residue modulo }6 & 0 &  1 &  2 &  3 &  4 &  5 \\ \hline
  L_7(\{2,3,5\})          & 0 & 13 & 20 & 33 & 10 & 23 \\
  L_7(\{2,3,5,7\})        & 0 &  7 & 14 & 21 & 10 & 17
\end{array}
\]
For example, in residue class three the two rows begin at $33$ and $21$, so both $21$ and $27$ require a $7$-square. Comparing all six columns gives
\[
  L_7(\{2,3,5,7\}) \setminus L_7(\{2,3,5\}) = \{7,14,17,21,27\}.
\]

\subsection{Strips of height \texorpdfstring{$9$}{9}}
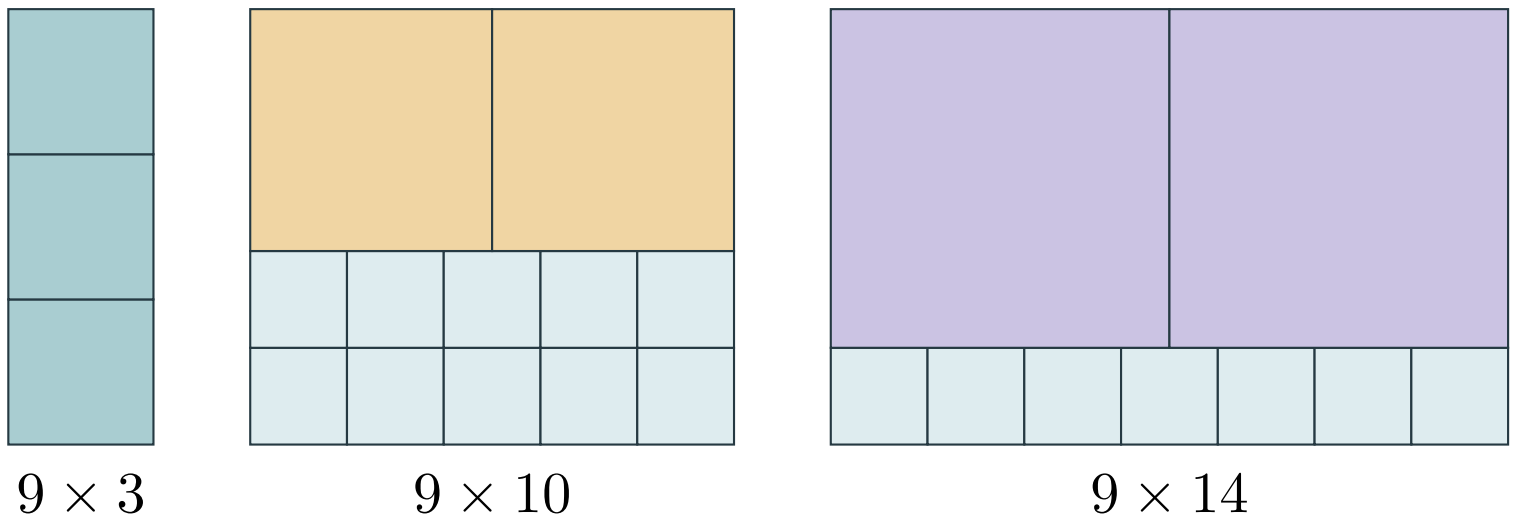
\begin{figure}[htbp]
\centering
\begin{tikzpicture}[tiling]
  \begin{scope}
    \tilegrid{0}{0}{3}{9}{3}
    \node[below] at (1.5,-0.2) {$9\times3$};
  \end{scope}

  \begin{scope}[shift={(5,0)}]
    \tilegrid{0}{0}{10}{4}{2}
    \tilegrid{0}{4}{10}{5}{5}
    \node[below] at (5,-0.2) {$9\times10$};
  \end{scope}

  \begin{scope}[shift={(17,0)}]
    \tilegrid{0}{0}{14}{2}{2}
    \tilegrid{0}{2}{14}{7}{7}
    \node[below] at (7,-0.2) {$9\times14$};
  \end{scope}
\end{tikzpicture}
\caption{Tilings of three height-$9$ rectangles. Only the length-$14$ construction uses squares of side length $7$.}
\label{fig:nine}
\end{figure}

We claim that
\[
  L_9(\{2,3,5\}) = \langle 3,10\rangle
  \qquad\text{and}\qquad
  L_9(\{2,3,5,7\}) = \langle 3,10,14\rangle.
\]
Figure~\ref{fig:nine} gives the required constructions. Joining copies of the first two blocks gives every length in $\langle 3,10\rangle$, and allowing the third also gives every length in $\langle 3,10,14\rangle$.

Conversely, suppose first that a $9\times n$ rectangle is tiled by squares of side lengths $2,3,5$, and let $b$ be the number of $5$-squares. No two $5$-squares have horizontal projections with overlapping interiors, since a vertical line crossing both would need height at least $10$. Thus $5b\le n$.

Number the unit rows from $0$ at the bottom to $8$ at the top. A vertical line through a $5$-square that misses all tile vertices has four units of height left, which must be filled by two $2$-squares. The height below the $5$-square is therefore $0$, $2$, or $4$. In particular, every $5$-square starts in an even-numbered row.

Give each cell weight $+1$ in the even-numbered rows and $-1$ in the odd-numbered rows. Each column has weight one, so the whole rectangle has weight $n$. A $2$-square has weight zero, and a $3$-square has weight $3$ or $-3$. Every $5$-square starts in a positive row, so it has three positive rows and two negative rows and contributes $5$. It follows that $n-5b$ is divisible by three. Since $5b\le n$, we have
\[
  n = 3a + 5b \qquad\text{for some integer } a \ge 0.
\]

We now show that $b\ne1$. Alternate the weights by column instead of by row. Each column has weight $9$ or $-9$, so the total weight is divisible by three. The contribution of each $2$-square or $3$-square is also divisible by three. A single $5$-square would contribute $5$ or $-5$, which is impossible.

If $b$ is even, then $5b$ is a multiple of ten. If $b$ is odd, then $b\ge3$, so $5b=15+10(b-3)/2$. In either case $3a+5b$ belongs to $\langle 3,10\rangle$. This proves the first equality.

Now allow squares of side length $7$, and let $c$ be their number. A vertical line through a $7$-square has just two units of height left, occupied by one $2$-square. Thus a $7$-square also starts in an even-numbered row and contributes $7$ under the row weighting. The horizontal projections of all $5$-squares and $7$-squares have disjoint interiors, since any two of these squares have combined height greater than $9$. As before, the row weighting gives divisibility by three and the disjoint projections give $5b+7c\le n$. Hence
\[
  n = 3a + 5b + 7c \qquad\text{for some integer } a \ge 0.
\]
Under the column weighting, a lone $5$-square or $7$-square would contribute $\pm5$ or $\pm7$, while the rectangle and all the other tiles have weights divisible by three. Thus $b+c\ne1$.

If $b+c=0$, then $n$ is a multiple of three. Otherwise, group the $b+c$ side lengths into pairs, using one triple if their number is odd. The possible pair sums are $10,12,14$, and the possible triple sums are $15,17,19,21$. All belong to $\langle 3,10,14\rangle$. Hence $5b+7c$, and therefore $n$, belongs to $\langle 3,10,14\rangle$. This proves the second equality.

Finally, both sets contain $3$, so it suffices to compare the first lengths in each residue class modulo three:
\[
\begin{array}{c|rrr}
  \text{Residue modulo }3 & 0 &  1 &  2 \\ \hline
  L_9(\{2,3,5\})          & 0 & 10 & 20 \\
  L_9(\{2,3,5,7\})        & 0 & 10 & 14
\end{array}
\]
Only the last column differs. With $7$-squares allowed, its lengths begin at $14$ and continue with $17,20,23,\ldots$; without them, the lengths begin at $20$. Thus
\[
  L_9(\{2,3,5,7\}) \setminus L_9(\{2,3,5\}) = \{14,17\}.
\]

\subsection{Completion of the classification}
Let $m\le n$. If $m<7$, a $7$-square cannot fit in the rectangle. If $m=8$, a vertical line through the interior of a $7$-square that misses all tile vertices would leave just one unit of height to be filled. Since every tile has side length at least $2$, this is impossible. The cases $m=7$ and $m=9$ were settled in the preceding subsections.

It remains to show that every rectangle with both dimensions at least $10$ can be tiled using squares of side lengths $2,3,5$. Every $6\times k$ rectangle with $k\ge2$ can be tiled by twos and threes, by writing $k$ as a sum of twos and threes and tiling each resulting $6\times2$ or $6\times3$ piece directly. We can therefore reduce the problem by removing strips of width $6$, as in the proof of \cite[Theorem~3]{mit}. Whenever a dimension is at least $16$, removing such a strip leaves that dimension at least $10$. It then suffices to tile the rectangles whose two dimensions lie between $10$ and $15$.

Suppose first that one side is $10$, $12$, or $15$. Use the pair of square sizes $(2,5)$, $(2,3)$, or $(3,5)$, respectively. In each case both sizes divide the chosen side, and every integer from $10$ through $15$ is a sum of the two sizes. Splitting the other side according to such a sum decomposes the rectangle into strips, each tiled by squares of a single size.

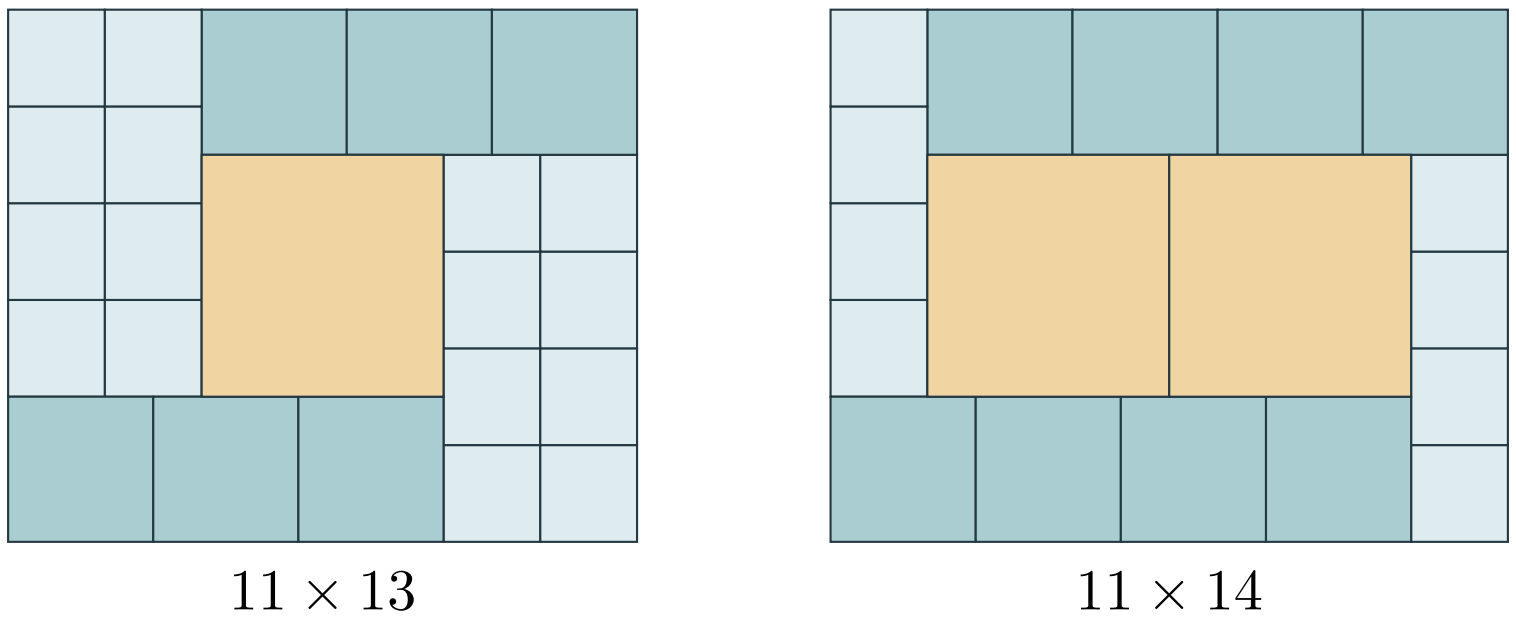
\begin{figure}[htbp]
\centering
\begin{tikzpicture}[tiling]
  \begin{scope}
    \tilegrid{9}{0}{4}{8}{2}
    \tilegrid{4}{8}{9}{3}{3}
    \tilegrid{0}{3}{4}{8}{2}
    \tilegrid{0}{0}{9}{3}{3}
    \tilegrid{4}{3}{5}{5}{5}
    \node[below] at (6.5,-0.2) {$11\times13$};
  \end{scope}

  \begin{scope}[shift={(17,0)}]
    \tilegrid{12}{0}{2}{8}{2}
    \tilegrid{2}{8}{12}{3}{3}
    \tilegrid{0}{3}{2}{8}{2}
    \tilegrid{0}{0}{12}{3}{3}
    \tilegrid{2}{3}{10}{5}{5}
    \node[below] at (7,-0.2) {$11\times14$};
  \end{scope}
\end{tikzpicture}
\caption{Tilings of the $11\times13$ and $11\times14$ rectangles using squares of side lengths $2$, $3$, and $5$.}
\label{fig:remaining}
\end{figure}

We are left with six rectangles, up to rotation, whose dimensions belong to $\{11,13,14\}$. The $14\times14$ square is tiled by twos. For the $11\times11$ square, split the height as $6+5$. The $6\times11$ strip is tiled by twos and threes, and the $5\times11$ strip splits into a $5\times5$ square and a $5\times6$ rectangle. For $13\times13$ and $14\times13$, split the height as $6+7$ and $7+7$, respectively, using the $7\times13$ tiling from Figure~\ref{fig:seven}. Figure~\ref{fig:remaining} gives tilings of the last two rectangles.

Adding back the removed strips gives a tiling by squares of side lengths $2,3,5$ for every rectangle with both dimensions at least $10$. The $9\times17$ rectangle requires a $7$-square, so $10$ is the least possible bound.

\clearpage
\section*{AI tools disclosure}
The author noticed that the open question of the MIT CompGeom Group could be settled using the coin problem: if a strip of fixed height has $7$-free tilings of two coprime lengths, then all sufficiently long strips of that height have $7$-free tilings. The author found such constructions by hand for height $7$ (and later noticed that they already appear in \cite{mit}), and proved that every rectangle with both sides at least $10$ can be tiled by squares of side lengths $2$, $3$, and $5$. This answers the question for the strips it asked about.

OpenAI's GPT-6.2 Astra was then used to determine exactly which rectangles of heights $7$ and $9$ require a square of side length $7$, which completed the classification. It was also used to search the literature, draw the figures in \LaTeX{}, and help with the writing. The author has checked all the arguments and is responsible for the content of the paper.

\end{document}